\documentclass[12pt]{article}
\usepackage{graphicx}
\usepackage{amsmath, amsthm, amssymb}
\usepackage[shortlabels]{enumitem}
\usepackage{mathtools}
\usepackage{tikz}
\usepackage[colorlinks]{hyperref}
\usepackage[noabbrev,capitalize]{cleveref}

\hypersetup{
  colorlinks=true,
  linkcolor=purple,
  citecolor=orange,
  filecolor=magenta,
  urlcolor=cyan,
  pdftitle={A candidate for a new tautological relation on M(4,27) in Chow},
}

\usepackage{fullpage}

\newcommand{\Mbar}{\overline{\mathcal{M}}}
\newcommand{\R}{\mathsf{R}}
\newcommand{\RH}{\mathsf{RH}}
\newcommand{\CH}{\mathsf{CH}}
\newcommand{\HH}{\mathsf{H}}
\newcommand{\JJ}{\mathsf{J}}
\newcommand{\QQQ}{\mathsf{Q}}
\newcommand{\QQQQ}{\mathsf{QQ}}
\newcommand{\BBB}{\mathsf{B}}
\newcommand{\Q}{\mathbb{Q}}
\newcommand{\Qbar}{\overline{\mathbb{Q}}}
\newcommand{\C}{\mathbb{C}}
\newcommand{\ThreeSpin}{\mathsf{3Spin}}
\newcommand{\CohRel}{\mathsf{CohRel}}
\newcommand{\ChowRel}{\mathsf{ChowRel}}
\newcommand{\AJ}{\mathsf{AJ}}
\DeclareMathOperator{\id}{id}

\newtheorem{thm}{Theorem}
\newtheorem{prop}[thm]{Proposition}
\newtheorem*{conjecture}{Conjecture}

\title{A candidate for a new tautological relation\\ on $\Mbar_{4,27}$ in Chow}
\author{Bochao Kong}
\date{December 2026}

\begin{document}

\maketitle

\begin{abstract}
  Let $\QQQ$ be the relation in the cohomological tautological ring
  $\RH^*(\Mbar_{2,14})$ constructed in \cite{CKPPPS}, which lies outside the space of
  $3$-spin relations and is expected to be nonzero in Chow.
  We glue $\QQQ$ to the pullback of $\QQQ$ to $\Mbar_{2,15}$ to obtain a class $\QQQQ$ of
  codimension $19$ on $\Mbar_{4,27}$. We prove that $\QQQQ$ is a cohomological relation
  which lies outside the space of $3$-spin relations. Assuming the Bloch--Beilinson
  conjecture, we prove that $\QQQQ$ is a relation in Chow, whether or not $\QQQ$ is.

  We end with a discussion of the role of AI in this work and of the importance of new
  foundational infrastructure for the study of the moduli of curves.
\end{abstract}

\section{Introduction}
\subsection{Tautological relations}
Let $\mathsf{S}^*_{g,n}$ be the strata algebra of the moduli space $\Mbar_{g,n}$ of stable
curves of genus $g$ with $n$ markings. The tautological
rings{\footnote{Unless otherwise specified, all cohomology and Chow groups are taken with $\mathbb{Q}$-coefficients.}}
in Chow and in cohomology are quotients
$$\mathsf{S}^*_{g,n} \rightarrow \R^*(\Mbar_{g,n}) \rightarrow \RH^*(\Mbar_{g,n})\, ,$$
and the kernels are the ideals of tautological relations,
$$\ThreeSpin^*_{g,n}\subset \ChowRel^*_{g,n} \subset \CohRel^*_{g,n}\subset
\mathsf{S}^*_{g,n}\, ,$$
where $\ThreeSpin^*_{g,n}$ is the explicit ideal of $3$-spin relations proposed by Pixton
\cite{Pix} and proven to hold in Chow in \cite{Janda,PPZ}.
Pixton conjectured
\begin{equation} \label{pixconj}
  \ThreeSpin^*_{g,n}= \ChowRel^*_{g,n}
\end{equation}
for all $g$ and $n$. A folklore conjecture is the equality
\begin{equation} \label{cycleconj}
  \ChowRel^*_{g,n} = \CohRel^*_{g,n}
\end{equation}
for all $g$ and $n$.

A class $\QQQ\in \mathsf{S}^9_{2,14}$ was constructed in \cite[Definition 1.1]{CKPPPS}
as an explicit linear combination of boundary strata classes.
The main results there are
\begin{equation}\label{qprop}
  \QQQ \in \CohRel^9_{2,14} \ \ \ \text{and} \ \ \ \QQQ \notin \ThreeSpin^9_{2,14}\, ,
\end{equation}
see \cite[Theorems 1.2 and 1.3]{CKPPPS}. As a consequence, at least one of the two
equalities \eqref{pixconj} and \eqref{cycleconj} fails for $(g,n)=(2,14)$.
Which one fails depends on \cite[Question 1.5]{CKPPPS}:
{\em is $\QQQ \in \ChowRel^9_{2,14}$?}
The expected answer is {\em no}: a conjecture of Harder implies that
$\QQQ$ is nonzero in Chow \cite[Theorem 1.6]{CKPPPS}.

A counterexample to Pixton's conjecture \eqref{pixconj} for $g=10^{60}$ and
$n=3\binom{10^{60}}{3}$ has been proposed by OpenAI \cite{OpenAI}. The author likes the approach of the proof, since it uses the virtual localization on
Quot schemes of surfaces of Marian--Oprea--Pandharipande \cite{MOP}, but the argument is
very obscure and hard to verify.
Our goal here is to explain how $\QQQ$ leads to a new candidate counterexample to
\eqref{pixconj} for $(g,n)=(4,27)$.

\subsection{The class \texorpdfstring{$\QQQQ$}{QQ}} \label{newclass}
Consider the gluing and forgetful maps
$$\xi:\Mbar_{2,\{1,\ldots,13,\star\}}\times \Mbar_{2,\{14,\ldots,27,\bullet\}}
\rightarrow \Mbar_{4,27}\, , \ \ \ \ \ \
\pi: \Mbar_{2,\{14,\ldots,27,\bullet\}} \rightarrow \Mbar_{2,\{14,\ldots,27\}}\, .$$
Let
\begin{equation}\label{z-def}
  \QQQQ = \xi_*\big(\QQQ \otimes \pi^*\QQQ\big)\ \in \ \mathsf{S}^{19}_{4,27}\, .
\end{equation}

\begin{center}
  \begin{tikzpicture}[
      vert/.style={circle,draw=black,fill=white,line width=0.85pt,
      minimum size=17mm,inner sep=0pt,align=center},
      edge/.style={draw=black,line width=0.85pt},
      leg/.style={draw=black!50,line width=0.55pt}
    ]
    \node[vert] (L) at (-2.7,0) {$\QQQ$};
    \node[vert] (R) at (2.7,0) {$\pi^*\QQQ$};
    \draw[edge] (L) -- (R)
    node[pos=0.08,above] {$\star$} node[pos=0.92,above] {$\bullet$};
    \foreach \i in {0,...,12}{
      \pgfmathsetmacro{\a}{112+\i*136/12}
      \draw[leg] (L.\a) -- ++(\a:0.62);
    }
    \foreach \i in {0,...,13}{
      \pgfmathsetmacro{\a}{-68+\i*136/13}
      \draw[leg] (R.\a) -- ++(\a:0.62);
    }
    \node[anchor=east] at (-4.35,0) {$1,\ldots,13$};
    \node[anchor=west] at (4.35,0) {$14,\ldots,27$};
  \end{tikzpicture}
\end{center}

\noindent The class $\QQQQ$ is again a linear combination of boundary strata classes
of $\Mbar_{4,27}$.

\begin{prop}\label{zth_rel}
  We have $\QQQQ \in \CohRel^{19}_{4,27}$ and $\QQQQ \notin \ThreeSpin^{19}_{4,27}$.
\end{prop}

The proof of Proposition~\ref{zth_rel} follows the methods of \cite[Section 7]{CKPPPS}
and is deferred to Section~\ref{sec:gluing}.
The pullback by $\pi$ in the definition \eqref{z-def} is used there to show
$\QQQQ \notin \ThreeSpin^{19}_{4,27}$.

\subsection{The Bloch--Beilinson conjecture}
Let $X$ be a nonsingular projective variety over $\Qbar$ of dimension $d$. The
homology and cohomology of $X$ are defined via the complex manifold $X(\C)$.
Let $\CH^i(X)_0 \subset \CH^i(X)$ be the subspace of homologically trivial
cycles. The Abel--Jacobi map of Griffiths,
$$\AJ: \CH^i(X)_0 \longrightarrow \JJ^i(X) =
\big(F^{d-i+1}\HH^{2d-2i+1}(X,\C)\big)^\vee\big/\, \HH_{2d-2i+1}(X,\Q)\, ,$$
takes values in the intermediate Jacobian of $X$ tensored with $\Q$, where $F$ is the
Hodge filtration on the cohomology of $X$, see \cite{Voi}.

\begin{conjecture}[Beilinson, Bloch]
  For every nonsingular projective variety $X$ over $\Qbar$, the Abel--Jacobi map $\AJ$ is
  injective.
\end{conjecture}

\noindent The conjecture originates in the work of Beilinson \cite{Bei} and Bloch \cite{Bl2}.
The formulation above follows \cite[Conjecture 9.12]{Jan2} and the subsequent remark.
In the author's view, the conjecture should be called the ``arithmetic'' Bloch--Beilinson
conjecture.

\begin{thm}\label{zth_BB}
  If the Bloch--Beilinson conjecture holds, then $\QQQQ \in \ChowRel^{19}_{4,27}$.
\end{thm}

By Proposition~\ref{zth_rel} and Theorem~\ref{zth_BB}, the Bloch--Beilinson conjecture and Pixton's
conjecture \eqref{pixconj} cannot both hold: an unconditional proof of
$\QQQQ \in \ChowRel^{19}_{4,27}$ would disprove Pixton's conjecture, and a proof of
$\QQQQ \notin \ChowRel^{19}_{4,27}$ would disprove the Bloch--Beilinson conjecture.
If the Bloch--Beilinson conjecture and
Harder's conjecture both hold, then all three ideals are distinct,
$$\ThreeSpin^*_{4,27}\subsetneq \ChowRel^*_{4,27} \subsetneq \CohRel^*_{4,27}\, ,$$
by \cite[Theorems 1.6 and 1.7]{CKPPPS}.

The idea of the proof of Theorem~\ref{zth_BB} is simple. The Chow class of $\QQQQ$ is
determined by the product $[\QQQ]\times[\QQQ]$ on
$\Mbar_{2,14}\times\Mbar_{2,14}$. While the Abel--Jacobi class of $[\QQQ]$ is
expected to be nonzero, the Abel--Jacobi map always vanishes on products of
homologically trivial cycles.

\section{Proof of Theorem \ref{zth_BB}}\label{sec:AJ}
Let $[\QQQ]\in \R^9(\Mbar_{2,14})$ be the Chow class of $\QQQ$. The Chow class of $\QQQQ$ is
$$[\QQQQ] = \xi_*\big([\QQQ]\times \pi^*[\QQQ]\big)
= \xi_*(\id\times \pi)^*\big([\QQQ]\times[\QQQ]\big) \, \in\, \R^{19}(\Mbar_{4,27})\, .$$
We will show
\begin{equation}\label{qqvan}
  [\QQQ]\times [\QQQ] = 0 \, \in\, \CH^{18}(\Mbar_{2,14}\times \Mbar_{2,14})\, .
\end{equation}

We first recall the definition of the Abel--Jacobi map. Let $X$ be a nonsingular
projective variety over $\Qbar$ of dimension $d$, and let $z\in \CH^i(X)_0$. Since $z$ is
homologically trivial, there exists a topological chain $\Gamma$ on $X(\C)$ of real dimension
$2d-2i+1$ with $\Q$-coefficients satisfying $\partial \Gamma = z$. Then, $\AJ(z)$ is the
class of the functional
\begin{equation}\label{AJdef}
  \omega \ \mapsto\ \int_\Gamma \omega\, , \ \ \ \ \ \omega \in F^{d-i+1}\HH^{2d-2i+1}(X,\C)\, ,
\end{equation}
where the class $\omega$ is represented by a closed form which is a sum of forms of type
$(p,q)$ with $p\geq d-i+1$. The functional \eqref{AJdef} is independent of the
choice of the form, and is well-defined up to the periods $\HH_{2d-2i+1}(X,\Q)$
which arise from the choice of $\Gamma$.

Let $z_1$ and $z_2$ be homologically trivial cycles on nonsingular projective
varieties $X_1$ and $X_2$ over $\Qbar$, and let $\partial \Gamma_1 = z_1$. The Abel--Jacobi
class of the product $z_1\times z_2$ is computed by the chain $\Gamma_1\times z_2$.
By the K\"unneth decomposition, the cohomology of $X_1\times X_2$ is spanned by the
classes of the forms $p_1^*\alpha\wedge p_2^*\beta$, where $p_1$ and $p_2$ are the
projections to the factors and $\alpha$ and $\beta$ are closed forms on $X_1$ and
$X_2$ of pure type. The same holds for every step of the Hodge filtration. For
such a form, we have
$$\int_{\Gamma_1\times z_2} p_1^*\alpha\wedge p_2^*\beta \ = \
\int_{\Gamma_1}\alpha \, \cdot \int_{z_2}\beta \ = \ 0\, ,$$
since the integral of the closed form $\beta$ over the homologically trivial cycle
$z_2$ vanishes. Therefore,
\begin{equation}\label{AJvan}
  \AJ(z_1\times z_2) = 0\, .
\end{equation}

Up to a finite cover, we treat the nonsingular Deligne--Mumford stack $\Mbar_{2,14}$ as a
nonsingular projective variety. Since $\Mbar_{2,14}$ and the boundary strata which define
$\QQQ$ are defined over $\Q$, the class $[\QQQ]$ is defined in the Chow group of
$\Mbar_{2,14}$ over $\Qbar$, and is homologically trivial by \eqref{qprop}. By
\eqref{AJvan}, the cycle $[\QQQ]\times[\QQQ]$ is homologically trivial with
$$\AJ\big([\QQQ]\times [\QQQ]\big) =0\, ,$$
so \eqref{qqvan} holds over $\Qbar$ by the Bloch--Beilinson conjecture, and therefore also
over $\C$ by base change. \qed

\section{Proof of Proposition \ref{zth_rel}}\label{sec:gluing}
The image of $\QQQQ$ in $\RH^*(\Mbar_{4,27})$ is the pushforward under $\xi$ of the
product of the images of $\QQQ$ and $\pi^*\QQQ$ in cohomology. Since the image
of $\QQQ$ in $\RH^*(\Mbar_{2,14})$ vanishes by \eqref{qprop}, we obtain
$\QQQQ \in \CohRel^{19}_{4,27}$.

To show $\QQQQ\notin \ThreeSpin^{19}_{4,27}$, we recover $\QQQ\otimes\QQQ$ from $\QQQQ$.
Let $\BBB$ be the stable
graph of the gluing map $\xi$: two vertices of genus $2$, carrying the markings
$1,\ldots,13$ and $14,\ldots,27$ respectively, connected by a single edge with
half-edges $\star$ and $\bullet$. The pullback $\xi^*\xi_*(\alpha)$ of a class
$$\alpha\, \in\, \mathsf{S}^*_{\BBB}=\mathsf{S}^*_{2,\{1,\ldots,13,\star\}}\otimes
\mathsf{S}^*_{2,\{14,\ldots,27,\bullet\}}$$
is defined by the excess intersection formula of \cite{GP} as a sum over the generic
$(\BBB,\BBB)$-structures $(\Gamma,f,g)$, see the proof of \cite[Lemma 7.3]{CKPPPS}.
The trivial structure, $\Gamma=\BBB$ with $f$ and $g$ the identity, contributes
$-(\psi_\star+\psi_\bullet)\cdot\alpha$. There are no other structures. Therefore,
\begin{equation}\label{selfint}
  \xi^*\QQQQ = \xi^*\xi_*\big(\QQQ\otimes \pi^*\QQQ\big)
  = -\,\psi_\star \QQQ\otimes \pi^*\QQQ \, -\, \QQQ\otimes \psi_\bullet \pi^*\QQQ\, .
\end{equation}
By the projection formula, as in the proof of \cite[Lemma 7.2]{CKPPPS},
$$\pi_*\pi^*\QQQ=0 \ \ \ \text{and} \ \ \
\pi_*(\psi_\bullet\cdot \pi^* \QQQ) = 16\cdot \QQQ\, .$$
After applying $\id\otimes \pi_*$ to \eqref{selfint}, we obtain
\begin{equation}\label{recov}
  (\id\otimes \pi_*)\, \xi^* \QQQQ = -16\cdot \QQQ\otimes \QQQ\, .
\end{equation}

Suppose $\QQQQ \in \ThreeSpin^{19}_{4,27}$. Since the $3$-spin relations are closed
under $\xi^*$ and $\pi_*$ by \cite[Section 5.3]{Pix2}, we have
$$(\id\otimes \pi_*)\, \xi^* \QQQQ\ \in \
\ThreeSpin^*_{2,14}\otimes \mathsf{S}^*_{2,14} + \mathsf{S}^*_{2,14}\otimes
\ThreeSpin^*_{2,14}\, .$$
Since $\QQQ\notin \ThreeSpin^9_{2,14}$ by \eqref{qprop}, the element $\QQQ\otimes \QQQ$
does not lie in the space on the right, which contradicts \eqref{recov}. \qed

\section{A proposal for new infrastructure}
The easy result stated in the main part of this article is a bait. What the author wants to
convey is that it is important for the moduli of curves community to build new foundational
infrastructure for the AI era.

\subsection{The relation \texorpdfstring{$\QQQQ$}{QQ}}
The investigation here began because the author was not satisfied with $\QQQ$ merely being a
relation in cohomology. The author's first naive idea was to glue two markings of $\QQQ$
to obtain relations on $\Mbar_{3,12}$. A quick validation with AI assistance showed that the
resulting classes vanish in Chow, but all of them are consequences of the WDVV relations.
The author then simply asked GPT-6.3 Astra whether something which works in Chow, and
is still outside of the $3$-spin relations, could be obtained starting from $\QQQ$. The class
$\QQQQ$ was proposed in response to this simple prompt.
The writing of this article was assisted by GPT and Claude.

\subsection{The Faber--Zagier investigation}
On the evening of Friday, December 11, 2026, GPT-6.3 Astra was released, and the author
decided to test it. The first prompt asked for a proof of the completeness of the
Faber--Zagier relations \cite{PP} on $\mathcal{M}_{24}$, in both Chow and cohomology.
The model returned a plausible proof. The author realized that any such calculation can now be prompted
by an elementary school student without much effort.

The model then demonstrated an incredible capability for computation. It extended the
check of the completeness of the Faber--Zagier relations to all $g\leq 40$ at very low cost,
both in token usage and in computing resources. A subsequent attempt pushed the
completeness of the Faber--Zagier relations to every genus $g$, for all degrees $d$
satisfying $2g\geq 5d+1$, and gave a different argument for the known case $d\geq g-2$
\cite{PPZ2}.

These results raise three questions.
\begin{enumerate}[(i)]
  \item {\em Validation.} The proofs returned by the models are plausible, but they have been
    reviewed only by the models themselves. They are usually complicated and obscurely written, and they arrive much faster than
    an expert can read them. How can they be validated?
  \item {\em Computation.} The proofs combine complicated arguments with computations
    which cannot be checked by hand. How can the computations be trusted?
  \item {\em Artifacts.} The investigations of the Faber--Zagier relations alone have produced
    about $50{,}000$ data artifacts, occupying $134$ GB. Artifacts of this size are hard to share.
    How can one collaborate on such results?
\end{enumerate}

\subsection{The proposal}
The author proposes an infrastructure with three parts, which together mitigate the
problems raised above.
\begin{enumerate}[(i)]
  \item {\em A Lean library.} In order to validate the proofs, it is necessary to formalize the
    foundations of the moduli of curves in Lean. This is plausible, since the Stacks project has
    already been formalized by different parties.
  \item {\em A computing cluster.} Because of the computational nature of the subject, a
    Lean repository alone is not enough. A conventional computing cluster, where numerical
    checks can be run, must be bound to it. Handing the computations over to a shared cluster
    also makes collaboration easier, since the artifacts are produced and kept in one place.
  \item {\em AI as the bridge.} The AI will be the bridge between the two types of checks.
    Lean will instruct the AI what to compute, and the AI can observe the computations in
    order to autoformalize the statements.
  \item[$(\star)$] {\em Persistent agents.} More ambitiously, persistent AI agents could work on
    this infrastructure 24/7 to discover patterns from computations, summarize them
    as new structural theorems, and turn them into trustworthy Lean proofs.
\end{enumerate}

The infrastructure could also
be open to the community, as a way to submit results and have them validated automatically.
It would also serve an educational purpose, as a trustworthy database where rigorous
facts are easy to find.

\bibliographystyle{plain}
\bibliography{main}

\vspace{12pt}
\noindent Department of Mathematics, Michigan State University\\
{\em E-mail address:} \href{mailto:kongboc1@msu.edu}{\texttt{kongboc1@msu.edu}}

\end{document}